\documentclass[11pt]{article}
\usepackage[T1]{fontenc}
\usepackage[utf8]{inputenc}
\usepackage{lmodern}
\usepackage{amsmath,amssymb,amsthm,mathtools}
\usepackage[letterpaper,textwidth=6.3in,textheight=9in,centering]{geometry}
\usepackage{microtype}
\usepackage{enumitem}
\usepackage[hidelinks]{hyperref}
\hypersetup{pdftitle={A noncircular eternal solution to Gage's area-preserving curvature flow},pdfsubject={Working research manuscript}}
\numberwithin{equation}{section}
\newtheorem{theorem}{Theorem}[section]
\newtheorem{proposition}[theorem]{Proposition}
\newtheorem{lemma}[theorem]{Lemma}
\newtheorem{corollary}[theorem]{Corollary}
\theoremstyle{definition}

\theoremstyle{remark}
\newtheorem{remark}[theorem]{Remark}
\newcommand{\R}{\mathbb R}
\newcommand{\Sone}{\mathbb S^1}

\newcommand{\dtheta}{\,\mathrm d\theta}
\newcommand{\dpsi}{\,\mathrm d\psi}
\newcommand{\ds}{\,\mathrm ds}

\newcommand{\nuout}{\nu}
\newcommand{\Nin}{N}
\newcommand{\er}{e_r}

\newcommand{\Kosc}{\mathcal K_{\mathrm{osc}}}
\DeclareMathOperator{\diam}{diam}

\newcommand{\norm}[1]{\left\lVert #1\right\rVert}
\newcommand{\abs}[1]{\left\lvert #1\right\rvert}
\newcommand{\ip}[2]{\left\langle #1,#2\right\rangle}
\setlist[enumerate,1]{label=\textup{(\roman*)},leftmargin=2em,itemsep=3pt}
\allowdisplaybreaks[1]

\makeatletter
\newcommand{\keywords}[1]{\gdef\@keywords{#1}}
\newcommand{\printkeywords}{%
  \ifx\@keywords\@empty\else
    \par\vspace{0.7em}\noindent\textbf{Keywords: }\@keywords\par\vspace{1.2em}%
  \fi}
\let\@keywords\@empty
\makeatother

\title{A noncircular eternal solution to Gage's area-preserving curvature flow%
}
\author{%
Ze-Yu Ye$^{1}$,\qquad Xiao-Liu Wang$^{2}$\thanks{Corresponding author: Xiao-Liu Wang}\\[0.5em]
{\small\itshape 1. School of Mathematics, Southeast University, Nanjing 210096, Jiangsu, China.}\\
{\small\itshape Email: 230268271@seu.edu.cn}\\[0.3em]
{\small\itshape 2. School of Mathematics, Southeast University, Nanjing 210096, Jiangsu, China.}\\
{\small\itshape Email: xlwang@seu.edu.cn}%
}

\date{\today}

\begin{document}
\maketitle
\begin{abstract}
It is well known that a round circle is the stationary solution to Gage's area-preserving curvature
flow and thus can also be regarded as an eternal solution. In this paper,  we construct a nonstationary eternal solution
$\{\Gamma_t\}_{t\in\mathbb{R}}$
to Gage's area-preserving curvature flow such that each
$\Gamma_t$ is a smooth, embedded, strictly convex closed curve invariant
under reflection in two fixed orthogonal axes. 
As $t\to-\infty$, the constructed solution becomes line-like in the sense that its transverse width tends to
zero while its longitudinal width tends to infinity. We also establish
necessary backward degeneration for arbitrary compact strictly convex
eternal solutions and deduce circle rigidity under subcritical backward
growth assumptions.
\end{abstract}
\printkeywords

\section{Introduction}\label{sec:intro}
Let $\Gamma_t$ be a smooth embedded closed curve oriented
counterclockwise in $\R^2$ for each $t\in I\subset\R$. Write $\kappa$ for its
signed curvature, $\Nin$ for its inward unit normal, $L(t)$ for its length,
and $A(t)$ for its enclosed area. A plane curvature flow generally takes the form
\begin{equation}\label{eq1.1}
 \frac{\partial \Gamma}{\partial t}(u,t)=V(u,t,\kappa,\theta)\Nin
 \quad\text{in}\quad S^1\times I,
\end{equation}
where $u$ is a position parameter independent of time and $\theta$ is the
normal angle. When $V=\kappa$, \eqref{eq1.1} becomes the classical curve
shortening flow (CSF). Gage--Hamilton~\cite{GageHamilton1986} proved that a
smooth embedded convex closed curve shrinks to a point in finite time and
becomes asymptotically circular after rescaling. Grayson~\cite{Grayson1987}
extended this result to arbitrary smooth embedded closed curves by showing
that they become convex before extinction. More generally, Andrews~\cite{Andrews1998} studied convex curves evolving by the power-type curvature flow $V=\frac{1}{\alpha}\Psi(\theta)\kappa^\alpha$, where $\alpha\neq0$ and $\Psi$ is a positive periodic function of the normal angle. The anisotropic flow $V=\Psi(\theta)\kappa$ corresponding to $\alpha=1$ was studied by Gage~\cite{Gage1993} and Gage--Li~\cite{GageLi1994}, with emphasis on convex curve evolution and self-similar shrinkers. In the isotropic case $\Psi\equiv1$, Andrews~\cite{Andrews2003} further classified the homothetically evolving solutions of $V=\frac{1}{\alpha}\kappa^\alpha$ and the possible limiting shapes. Related self-similar problems for anisotropic affine curve shortening were studied by Ai--Chou--Wei~\cite{AiChouWei2001}, Jiang--Wang--Wei~\cite{JiangWangWei2011}, and Jiang--Wei~\cite{JiangWei2016}. For many of these power-type local curvature flows, solutions starting from strictly convex embedded closed curves become extinct in finite time.

A natural way to prevent such finite-time extinction is to impose a global
geometric constraint. In this direction, Gage~\cite{Gage1986} introduced the
area-preserving curvature flow
\begin{equation}\label{eq:flow-intro}
\frac{\partial \Gamma_t}{\partial t}= \big( \kappa-\lambda(t) \big)\Nin, \qquad \lambda(t)=\frac{2\pi}{L(t)}.
\end{equation}
The flow \eqref{eq:flow-intro} preserves the enclosed area while decreasing
the length according to
\begin{equation}\label{eq:length-intro}
 \frac{\mathrm dL}{\mathrm dt}
 =-\int_{\Gamma_t}(\kappa-\lambda)^2\ds.
\end{equation}
Thus it is the $L^2$-gradient flow of length subject to the enclosed-area
constraint. Gage~\cite{Gage1986} showed that a smooth strictly convex initial
curve gives a global forward solution which remains strictly convex and
converges smoothly to a circle with the same area. Tsai--Wang~\cite{TsaiWang2015}
subsequently studied power-type area-preserving and length-preserving
nonlocal curvature flows for convex closed curves.

The forward theory has also been developed beyond the strictly convex
setting. Dittberner~\cite{Dittberner2021} obtained singularity and convergence
results for planar curve flows with a global forcing term under suitable
geometric assumptions. For Gage's area-preserving curvature flow,
Gao--Pan~\cite{GaoPan2023} proved global existence and eventual circularity
for centrosymmetric star-shaped initial curves, while
Gao--Zhang--Zhang~\cite{GaoZhangZhang2024} proved global existence for smooth
embedded star-shaped initial curves. Miura~\cite{Miura2024} established
asymptotic circularity for immortal solutions in a broader class of
area-preserving curvature flows. For further background on curve shortening
and related geometric flows, we refer the reader to the monograph of
Chou--Zhu~\cite{ChouZhu2001}.

These forward results naturally lead to the question of backward behavior.
A solution is called \emph{ancient} if it is defined on $(-\infty,T)$ for
some finite $T$, and \emph{eternal} if it is defined for all $t\in\R$.
For the CSF, Daskalopoulos--Hamilton--\v{S}e\v{s}um~\cite{DHS2010}
proved that the only compact convex ancient solutions are the shrinking
circles and the Angenent ovals. Bourni--Langford--Tinaglia~\cite{BLT2020}
completed the convex classification by including stationary lines and
Grim Reaper translators in the noncompact case. Wang~\cite{Wang2011} also
proved that a convex ancient CSF which sweeps out the whole plane must
consist of shrinking circles.

For the power curvature flow with normal velocity $\kappa^\alpha$,
Chen~\cite{Chen2015} proved, for $\alpha>1/2$, that compact convex ancient
solutions sweeping out the whole plane are shrinking circles, while the
others lie in a strip. Bourni--Clutterbuck--Nguyen--Stancu--Wei--Wheeler~\cite{BCNSWW2022}
constructed compact convex embedded ancient solutions for
$\alpha\in(1/2,1)$ and obtained classification results for $\alpha\in(2/3,1)$.
Choi--Sun~\cite{ChoiSun2022,ChoiSun2025} constructed non-homothetic
finite-entropy ancient solutions and obtained classification results for
sub-affine-critical powers, together with finite-entropy rigidity in the
super-affine-critical regime.

At the affine-critical power $\alpha=1/3$, Chen~\cite{ChenAffine2015} and,
independently, Ivaki~\cite{Ivaki2016} classified compact convex ancient
solutions as shrinking ellipses. In higher dimensions,
Loftin--Tsui~\cite{LoftinTsui2008} classified compact strictly convex ancient
solutions of the affine normal flow as shrinking ellipsoids. For
anisotropic curve shortening flow, Bourni--Richards~\cite{BourniRichards2024}
constructed compact convex ancient solutions and translators, and proved
uniqueness among convex ancient solutions contained in a strip of
prescribed width and in no smaller strip.

Beyond the convex closed setting, Zhang--Olson--Khan--Angenent~\cite{ZhangOlsonKhanAngenent2023}
constructed compact embedded ancient CSF solutions which are nonconvex for
sufficiently negative times. For curves with boundary,
Bourni--Langford~\cite{BourniLangford2023} and
Langford--Liu--McNamara~\cite{LangfordLiuMcNamara2025} studied convex ancient
curve-shortening flows in the disc with free and mixed boundary conditions,
respectively. In the mixed boundary problem, the constructed ancient
solutions are eternal when the fixed endpoint lies in the interior of the
disc away from its center.

In centro-affine geometry, Jiang--Yang--Yu~\cite{JiangYangYu2023} studied
long-time existence and backward behavior for a curve flow, while
Jiang--Qu--Yang~\cite{JiangQuYang2026} obtained an eternal-solution rigidity
theorem for a hypersurface flow. Their backward and rigidity results
require uniform bounds on the centro-affine curvature and the squared norm
of the Tchebychev vector field, respectively.

In contrast, the backward theory for Gage's area-preserving curvature flow
is much less understood. Cernomazov~\cite{Cernomazov2025} constructed
noncircular homothetic shrinkers among strictly locally convex closed
immersed curves. Such nonstationary homothetic solutions necessarily have
zero algebraic area and hence lie outside the embedded, strictly convex,
positive-area class considered here; see~\cite[Remark~1.7]{Cernomazov2025}.
On the other hand, every round circle is a stationary eternal solution of
\eqref{eq:flow-intro}. It is therefore natural to ask whether this class
also contains nonstationary eternal solutions.

Motivated by the above works, our main purpose in this paper is to answer
this question affirmatively. We construct a solution with two fixed
reflection symmetries by taking a suitable limit of forward Gage
area-preserving curvature flows starting from increasingly elongated
ellipses of fixed area. We also establish necessary backward degeneration
and circle rigidity for compact strictly convex eternal solutions without
symmetry assumptions.

Our first result is as follows.
Here and throughout, \emph{strictly convex} means that the curve bounds
a convex body and has $\kappa>0$ everywhere.

\begin{theorem}[Existence of a noncircular eternal solution]\label{thm:existence}
For every $A>0$ there is a smooth eternal solution
$\{\Gamma_t\}_{t\in\R}$ of \eqref{eq:flow-intro} such that:
\begin{enumerate}
 \item each $\Gamma_t$ is an embedded strictly convex closed curve
 enclosing area $A$;
 \item each $\Gamma_t$ is invariant under the reflections
 $(x,y)\mapsto(-x,y)$ and $(x,y)\mapsto(x,-y)$;
 \item $\Gamma_0$ is not a circle, and $\Gamma_t$ converges smoothly,
 up to parametrization, to the circle centered at the origin with
 radius $\sqrt{A/\pi}$ as $t\to+\infty$;
 \item if $w(t)$ and $d(t)$ denote the vertical and horizontal widths of
 $\Gamma_t$, respectively, then
 \[
  w(t)\longrightarrow0,\qquad d(t)\longrightarrow\infty
  \qquad (t\to-\infty).
 \]
\end{enumerate}
The time origin may be chosen so that the vertical width of $\Gamma_0$ is
$\sqrt{A/\pi}$ at $t=0$.
\end{theorem}
Set
\begin{equation}\label{eq:def-D-intro}
 D(t)=L(t)^2-4\pi A,
 \qquad \omega=\frac{\pi}{A},
 \qquad F=\kappa-\lambda.
\end{equation}
The following theorem can be applied to all compact
strictly convex eternal solutions, without any reflection symmetry. 
\begin{theorem}[Backward degeneration and rigidity]\label{thm:growth-intro}
Let $\{\Gamma_t\}_{t\in\R}$ be a compact strictly convex eternal
solution of \eqref{eq:flow-intro}, enclosing area $A>0$.
If $D(t_*)>0$ at one time $t_*$, then, for $t\le t_*$,
\begin{equation}\label{eq:backward-D-intro}
 D(t)\ge D(t_*)e^{2\omega(t_*-t)}.
\end{equation}
Consequently, for each of
\[
 Q(t)=L(t),\qquad
 Q(t)=\max_{\Gamma_t}\kappa,\qquad
 Q(t)=\norm{F(\cdot,t)}_{\infty},
\]
there is a constant $c_Q>0$ such that
$Q(t)\ge c_Qe^{\omega(t_*-t)}$ for all sufficiently negative $t$.
In particular, the solution is a fixed circle if, for at least one
of these three quantities,
\begin{equation}\label{eq:rigidity-main}
 \liminf_{t\to-\infty}e^{\omega t}Q(t)=0.
\end{equation}
\end{theorem}

Theorem~\ref{thm:growth-intro} is an elementary consequence of Gage's
classical isoperimetric curvature inequality~\cite{Gage1983} and records
necessary backward degeneration. In particular, a polynomial backward
bound for length, maximum curvature, or normal speed forces stationarity.

The choice of parametrization is important in the proof of
Theorem~\ref{thm:existence}. The normal-angle parametrization is convenient
for Tso's support-function estimate~\cite{Tso1985,TsaiWang2015}, but
differentiation in this coordinate involves $1/\kappa$, which may not be
uniformly bounded. We therefore use it only for a scalar maximum estimate
and then pass to radial coordinates. Concentric inner and outer ball bounds
control the radial parametrizations independently of a positive curvature
lower bound. Strict convexity of the limit is proved by the strong maximum
principle after smooth convergence has been obtained.

We organize the subsequent sections in this way. In
Section~\ref{sec:prelim}, we collect the evolution identities and geometric
estimates needed later. Section~\ref{sec:approx} introduces the approximating
flows and the fixed-width normalization. In Section~\ref{sec:regularity}, we
derive uniform curvature and higher-order estimates on compact time
intervals. Section~\ref{sec:limit} constructs the eternal limit and proves
its strict convexity and noncircularity. Finally, Section~\ref{sec:rigidity}
establishes the backward degeneration and circle-rigidity results,
including the line-like backward behavior of the constructed solution.

\section{Notation and preliminary identities}\label{sec:prelim}
Throughout, $\Sone=\R/(2\pi\mathbb Z)$. The unit tangent is denoted by
$T$, the inward unit normal by $\Nin$, and the outward unit normal
by $\nuout=-\Nin$. Our sign convention is
\begin{equation}\label{eq:frenet}
 \partial_sT=\kappa\Nin,
 \qquad \partial_s\Nin=-\kappa T.
\end{equation}
We write $K_t$ for the compact convex body bounded by $\Gamma_t$.
The symbols $\theta$ and $\psi$ will always mean, respectively, the
\emph{outward normal angle} and the \emph{polar angle about the fixed
origin}. A tangent angle differs from $\theta$ by $\pi/2$.
A time derivative in either coordinate is taken with that coordinate
fixed. The arc-length operator $\partial_s$ is defined separately on
each time slice and is not a fixed space-time coordinate derivative.

\subsection{Basic evolution equations}
As in Section~\ref{sec:intro}, let
$\Gamma=\Gamma(u,t):\Sone\times I\to\R^2$ be a smooth parametrization
of the evolving curves $\Gamma_t$, where the position parameter
$u\in\Sone$ is independent of time. More generally, when a tangential
component is included in the parametrized evolution, we write
\begin{equation}\label{eq:general-motion}
 \frac{\partial\Gamma}{\partial t}=F\Nin+\eta T.
\end{equation}
Here $F$ is the normal speed and $\eta$ is the tangential component of
the velocity. The tangential component changes only the parametrization
and does not affect the geometric evolution of the curves (see, for instance,  Gage~\cite{Gage1986}). Put
$g=|\Gamma_u|$, so that $\partial_s=g^{-1}\partial_u$. Differentiation of
\eqref{eq:general-motion} gives
\begin{align}
 g_t&=(\eta_s-\kappa F)g,\label{eq:metric}\\
 [\partial_t,\partial_s]&=(\kappa F-\eta_s)\partial_s,
 \qquad T_t=(F_s+\kappa\eta)\Nin,\label{eq:commutator}\\
 \kappa_t&=F_{ss}+\kappa^2F+\eta\kappa_s.\label{eq:curvature-general}
\end{align}
For example, the first identity and the tangent-vector identity follow by
resolving $\partial_s(F\Nin+\eta T)$ into tangential and normal
components. Differentiating the first Frenet identity, using the
commutator in \eqref{eq:commutator}, gives
\eqref{eq:curvature-general}. These are the usual geometric evolution
identities; compare~\cite{Gage1986,Mader2015}.

For $F=\kappa-\lambda$, the nonlocal term is spatially constant, and
\begin{equation}\label{eq:curvature-with-tangential}
 \kappa_t=\kappa_{ss}+\kappa^2(\kappa-\lambda)+\eta\kappa_s.
\end{equation}
The last term records the effect of the tangential component of the
chosen parametrization.

\begin{lemma}[Area, length, and average curvature]\label{lem:evolution}
Along a smooth embedded convex solution of \eqref{eq:flow-intro},
\begin{align}
 A'(t)&=0,\label{eq:area-evol}\\
 L'(t)&=-\int_{\Gamma_t}\kappa^2\ds+\frac{4\pi^2}{L(t)}
       =-\int_{\Gamma_t}(\kappa-\lambda)^2\ds,\label{eq:length-evol}\\
 \lambda'(t)&=\frac{2\pi}{L(t)^2}
                 \int_{\Gamma_t}(\kappa-\lambda)^2\ds\ge0.\label{eq:lambda-evol}
\end{align}
Moreover,
\begin{equation}\label{eq:iso-basic}
 L(t)\ge2\sqrt{\pi A},\qquad
 0<\lambda(t)\le\sqrt{\frac\pi A}.
\end{equation}
\end{lemma}
\begin{proof}
The first variation formula gives $A'=-\int_{\Gamma_t}F\,ds=0$.
Moreover, by \eqref{eq:metric},
$L'=\int_{\Gamma_t}(\eta_s-\kappa F)\,ds
=-\int_{\Gamma_t}\kappa F\,ds$.
Taking $F=\kappa-\lambda$ and using $\lambda=2\pi/L$ yields
\eqref{eq:length-evol}, while differentiating $\lambda=2\pi/L$
gives \eqref{eq:lambda-evol}. Finally, \eqref{eq:iso-basic}
follows from the isoperimetric inequality.
\end{proof}

\begin{theorem}[Classical forward theory]\label{thm:forward}
A smooth embedded strictly convex closed initial curve generates a
unique smooth geometric solution of \eqref{eq:flow-intro} for all
forward times. The solution remains strictly convex, preserves its
enclosed area, and converges smoothly, up to parametrization, to a
circle of the same area as time approaches infinity.
\end{theorem}
This is the theorem of Gage~\cite{Gage1986}; see also
\cite[Theorem~1.2 and Section~2.1]{TsaiWang2015} with power $\alpha=1$.

\subsection{Support function for strictly convex curves}
For a strictly convex curve, let $\Gamma(\theta,t)$ denote its
parametrization by the outward normal angle
$\nuout(\theta)=(\cos\theta,\sin\theta)$, and put
$h(\theta,t)=\ip{\Gamma(\theta,t)}{\nuout(\theta)}$. By direct calculation, one obtains 
\begin{equation}\label{eq:support}
 \Gamma=h\nuout+h_\theta T,
 \qquad h+h_{\theta\theta}=\frac1\kappa,
 \qquad |\Gamma_\theta|=\frac1\kappa
\end{equation}
and 
\begin{equation}\label{eq:support-evol}
 h_t=\lambda-\kappa,
 \qquad \kappa_t=\kappa^2(\kappa_{\theta\theta}+\kappa-\lambda).
\end{equation}
Let $d$ and $w$ denote horizontal and vertical widths. Elementary
projection estimates give
\begin{equation}\label{eq:length-width}
 2d\le L,\qquad 2w\le L,\qquad L\le2(d+w).
\end{equation}
For the last inequality use
$\ds\le|\mathrm dx|+|\mathrm dy|$ and convexity, which gives
$\int|\mathrm dx|=2d$ and $\int|\mathrm dy|=2w$.
Also, using \eqref{eq:support} yields the Cauchy perimeter identity
\begin{equation}\label{eq:cauchy}
 L=\int_0^\pi\bigl(h(\theta)+h(\theta+\pi)\bigr)\dtheta
 \le\pi\diam(K).
\end{equation}

\begin{lemma}[Geometry of two reflection symmetries]\label{lem:diamond}
Suppose a convex body $K$ of area $A>0$ is invariant under reflection
in each coordinate axis. If its horizontal and vertical widths are
$d,w$, then
\begin{equation}\label{eq:diamond-area}
 \frac{dw}{2}\le A\le dw,
\end{equation}
and
\begin{equation}\label{eq:diamond-ball}
 B_{\min\{d,w\}/(2\sqrt2)}(0)
 \subset K\subset
 B_{\sqrt{d^2+w^2}/2}(0).
\end{equation}
\end{lemma}
\begin{proof}
The two reflection symmetries and convexity imply that
$(\pm d/2,0),(0,\pm w/2)\in K$. Hence the diamond with these four vertices
is contained in $K$, while
$K\subset[-d/2,d/2]\times[-w/2,w/2]$. Their areas are $dw/2$ and $dw$,
respectively, which gives \eqref{eq:diamond-area}. The inradius of the diamond is
$dw/(2\sqrt{d^2+w^2})\ge \min\{d,w\}/(2\sqrt2)$, while the outer rectangle is
contained in $B_{\sqrt{d^2+w^2}/2}(0)$. Thus \eqref{eq:diamond-ball} follows.
\end{proof}

\begin{lemma}[A width differential inequality]\label{lem:width-ode}
Along a smooth strictly convex solution enclosing area $A>0$,
its vertical width satisfies
\begin{equation}\label{eq:width-ode}
 w'(t)\le\frac{2\pi}{A}w(t).
\end{equation}
Reflection symmetry is not needed for this inequality.
\end{lemma}
\begin{proof}
Since $w=h(\pi/2)+h(3\pi/2)$, \eqref{eq:support-evol} gives
$w'=2\lambda-\kappa_{\rm top}-\kappa_{\rm bottom}\le2\lambda$.
The enclosing rectangle gives $A\le dw$, whereas $L\ge2d$.
Consequently $\lambda=2\pi/L\le\pi/d\le\pi w/A$.
\end{proof}

\section{Thin initial curves and a fixed-width normalization}\label{sec:approx}
We first work with $A=\pi$. General area is recovered at the end by a
fixed parabolic dilation. For $0<\varepsilon<1$, take the ellipse
\begin{equation}\label{eq:ellipse}
 E_\varepsilon=
 \left\{(x,y):\frac{x^2}{(2/\varepsilon)^2}
                   +\frac{y^2}{(\varepsilon/2)^2}=1\right\}.
\end{equation}
Its enclosed area is $\pi$ and its vertical width is $\varepsilon$.
Let $\widehat\Gamma^\varepsilon_\sigma$, $\sigma\ge0$, be its forward
Gage area-preserving curvature flow. Both coordinate reflections are preserved by uniqueness.

\begin{lemma}[First hitting times]\label{lem:hitting}
There is a finite first time $T_\varepsilon>0$ at which
$\widehat\Gamma^\varepsilon_\sigma$ has vertical width $1$, and
\begin{equation}\label{eq:hitting-bound}
 T_\varepsilon\ge\frac12\log\frac1\varepsilon.
\end{equation}
\end{lemma}
\begin{proof}
By Theorem~\ref{thm:forward}, the flow tends to a unit circle, whose
vertical width is $2$. Its limiting center is the origin because both
fixed reflections persist. Continuity of width gives a first time
with width $1$. Lemma~\ref{lem:width-ode} implies
$\widehat w_\varepsilon(\sigma)\le\varepsilon e^{2\sigma}$;
evaluating at $T_\varepsilon$ proves \eqref{eq:hitting-bound}.
No monotonicity of width is being assumed.
\end{proof}

Define the time-translated flows by
\begin{equation}\label{eq:shifted}
 \Gamma_t^\varepsilon=
 \widehat\Gamma^\varepsilon_{T_\varepsilon+t},
 \qquad -T_\varepsilon\le t<\infty.
\end{equation}
Then write $K_t^\varepsilon,d_\varepsilon(t),w_\varepsilon(t)$ for the corresponding bodies and widths. 

\begin{lemma}[Bounds on the negative-time part]\label{lem:negative-bounds}
For $-T_\varepsilon\le t\le0$,
\begin{align}
 e^{2t}\le w_\varepsilon(t)\le1,
 \qquad w_\varepsilon(0)=1,\label{eq:w-negative}\\
 \frac\pi{w_\varepsilon(t)}
 \le d_\varepsilon(t)
 \le\frac{2\pi}{w_\varepsilon(t)}.\label{eq:d-negative}
\end{align}
\end{lemma}
\begin{proof}
The upper width bound follows from the definition of the first hitting
time. Integrating $w'\le2w$ from $t$ to $0$ gives
$1\le e^{-2t}w(t)$, which proves the lower bound.
The bounds for $d$ are exactly \eqref{eq:diamond-area} with $A=\pi$.
\end{proof}

\begin{proposition}[Concentric bounds on bounded time intervals]\label{prop:balls}
For every $S>0$ there are $0<r_S<R_S<\infty$ such that, whenever
$T_\varepsilon>S$,
\begin{equation}\label{eq:balls}
 B_{r_S}(0)\subset K_t^\varepsilon\subset B_{R_S}(0),
 \qquad -S\le t\le S.
\end{equation}
The constants are independent of $\varepsilon$ and are constant in
time on the displayed interval. In particular, the origin is common to
all these radial and support-function representations.
\end{proposition}
\begin{proof}
On $[-S,0]$, Lemma~\ref{lem:negative-bounds} gives
\[
 e^{-2S}\le w_\varepsilon\le1,
 \qquad \pi\le d_\varepsilon\le2\pi e^{2S}.
\]
Lemma~\ref{lem:diamond} consequently permits
\begin{equation}\label{eq:rminus}
 r_S^- =\frac{e^{-2S}}{2\sqrt2},
 \qquad R_S^- =\pi e^{2S}+1.
\end{equation}
At $t=0$, \eqref{eq:length-width} yields
$L_\varepsilon(0)\le4\pi+2=:C_0$.
By \eqref{eq:length-evol}, $L_\varepsilon(t)\le C_0$ for all $t\ge0$.
The inequalities $d,w\le L/2$ and $\pi\le dw$ then give
\[
 \frac{2\pi}{C_0}\le d_\varepsilon,w_\varepsilon\le\frac{C_0}{2}
 \qquad(t\ge0).
\]
Thus we may take
\begin{equation}\label{eq:rplus}
 r^+=\frac{\pi}{\sqrt2 C_0},
 \qquad R^+=\frac{C_0}{2\sqrt2}
\end{equation}
for the nonnegative-time part. Setting
$r_S=\min\{r_S^-,r^+\}$ and $R_S=\max\{R_S^-,R^+\}$ proves the claim.
\end{proof}

\begin{remark}\label{rem:quantifiers}
The statement in Proposition~\ref{prop:balls} has the order of quantifiers
``for every fixed $S$, uniformly for sufficiently small $\varepsilon$.''
There is no claim of a positive lower radius or finite upper radius
valid for all $t\in\R$ at once. To obtain interior estimates on
$[-S,S]$, we will apply the proposition on a larger interval, for
example $[-S-3,S+3]$, and hence require $T_\varepsilon>S+3$.
\end{remark}

\section{Uniform interior estimates without a curvature lower bound}\label{sec:regularity}
The estimates in this section are local in time. Their constants depend
on concentric geometric bounds and the distance to the time endpoints,
but not on the minimum curvature of the approximating flows.

\subsection{An initial-curvature-independent Tso estimate}
\begin{lemma}[Interior curvature upper bound]\label{lem:tso}
Suppose a smooth strictly convex Gage area-preserving curvature flow satisfies
\[
 B_r(0)\subset K_t\subset B_R(0),\qquad a\le t\le b,
\]
where $r,R>0$ are fixed. Put $\beta=r/2$. Then for $a<t\le b$,
\begin{equation}\label{eq:tso-bound}
 \max_{\Gamma_t}\kappa
 \le R\max\left\{\frac4{\beta^2},
                       \frac1{\beta\sqrt{t-a}}\right\}.
\end{equation}
In particular, this bound does not involve the curvature at time $a$.
\end{lemma}
\begin{proof}
Work at fixed outward normal angle and let $h$ be the support function
about the fixed origin. Then $r\le h\le R$. Set
$Z=\kappa/(h-\beta)$. Combining \eqref{eq:support} and
\eqref{eq:support-evol}, we obtain
\begin{align}\label{eq:tso-exact}
 Z_t={}&\kappa^2Z_{\theta\theta}
 +\frac{2\kappa^2h_\theta}{h-\beta}Z_\theta
 +2Z^2-\beta\kappa Z^2
 -\lambda\kappa Z-\frac{\lambda Z}{h-\beta}.
\end{align}
This is the support-function quotient used in Tso's method (see
\cite{Tso1985} and \cite[Section~2.2]{TsaiWang2015} for reference).
Since $\lambda\ge0$ and $\kappa=(h-\beta)Z\ge\beta Z$,
\begin{equation}\label{eq:tso-ineq}
 Z_t\le\kappa^2Z_{\theta\theta}
 +\frac{2\kappa^2h_\theta}{h-\beta}Z_\theta
 +2Z^2-\beta^2Z^3.
\end{equation}
For $M(t)=\max_\theta Z(\theta,t)$, the upper right Dini derivative
therefore satisfies
\[
 D^+M\le2M^2-\beta^2M^3.
\]
Above $4/\beta^2$ the right-hand side is at most
$-(\beta^2/2)M^3$. The comparison principle gives
\[
 M(t)\le\max\left\{4/\beta^2,\,1/(\beta\sqrt{t-a})\right\}.
\]
Finally, $\kappa=(h-\beta)Z\le RZ$.
\end{proof}

\begin{remark}
No uniform nondegeneracy of the inverse Gauss maps is required in
Lemma~\ref{lem:tso}. For each approximant the map is smooth, and at a
spatial maximum the first-order term vanishes while
$\kappa^2Z_{\theta\theta}\le0$. Uniform positive ellipticity is not
needed for this scalar upper estimate. Also, $\beta$ is fixed on the
chosen time interval; there is no omitted $\beta'(t)$ term.
\end{remark}

\subsection{Radial coordinate representation}
For each fixed $t$, since $K_t$ is convex and contains the origin in its
interior, $\Gamma_t$ can be parametrized by the polar angle $\psi$.
We denote this radial parametrization of the same curve by
\[
\begin{aligned}
Y(\psi,t)&=\Gamma(u(\psi,t),t)=\rho(\psi,t)e_r(\psi),
&\qquad q&=\sqrt{\rho^2+\rho_\psi^2},\\
e_r(\psi)&=(\cos\psi,\sin\psi),
& e_\psi(\psi)&=(-\sin\psi,\cos\psi).
\end{aligned}
\]
For convex bodies containing the origin in their interior, this is a
smooth parametrization of the entire boundary. Its geometric quantities
are
\begin{align}
 T&=\frac{\rho_\psi e_r+\rho e_\psi}{q},
 &\Nin&=\frac{-\rho e_r+\rho_\psi e_\psi}{q},
 &ds&=q\,d\psi, \label{eq:radial-frame}\\
 \kappa&=\frac{\rho^2+2\rho_\psi^2-\rho\rho_{\psi\psi}}{q^3},
 &h&=-\ip{Y}{\Nin}=\frac{\rho^2}{q}.
 \label{eq:radial-k}
\end{align}
If
$B_r(0)\subset K_t\subset B_R(0)$, convexity gives $h\ge r$.
Consequently,
\begin{equation}\label{eq:radial-C1}
 r\le \rho\le R,\qquad
 r\le q\le \frac{R^2}{r}.
\end{equation}
At fixed $\psi$, $Y_t=\rho_t e_r$. Since \eqref{eq:radial-frame} gives
$e_r=-(\rho/q)N+(\rho_\psi/q)T$, comparison with the prescribed normal
velocity $\kappa-\lambda$ yields
\begin{align}
 Y_t&=(\kappa-\lambda)\Nin+\eta T,\label{eq:radial-motion}\\
 \rho_t&=(\lambda-\kappa)\frac q\rho,
 &\eta&=(\lambda-\kappa)\frac{\rho_\psi}{\rho}.\label{eq:radial-speed}
\end{align}
Substituting \eqref{eq:radial-k} gives the scalar equation
\begin{equation}\label{eq:radial-pde}
 \rho_t=
 \frac{\rho_{\psi\psi}}{\rho^2+\rho_\psi^2}
 -\frac{\rho^2+2\rho_\psi^2}{\rho(\rho^2+\rho_\psi^2)}
 +\lambda(t)\frac{\sqrt{\rho^2+\rho_\psi^2}}{\rho},
 \qquad
 \lambda(t)=\frac{2\pi}{\int_0^{2\pi}q\dpsi}.
\end{equation}
Its leading coefficient obeys
\begin{equation}\label{eq:radial-ellipticity}
 \frac{r^2}{R^4}\le q^{-2}\le r^{-2}.
\end{equation}

\begin{lemma}[Interior smooth bounds in radial coordinates]\label{lem:radial-regularity}
Fix $A>0$, a bounded interval $I=[a,b]$, and constants $0<r<R$.
Let $\Gamma_t^j$ be smooth strictly convex Gage area-preserving curvature flows of area $A$ on
$I$, with
$B_r(0)\subset K_t^j\subset B_R(0)$ for every $j,t$.
If $J\Subset(a,b)$ is a compact time interval, then for every pair
of nonnegative integers $m,n$ there is a constant $C_{m,n,J}$ such that
\begin{equation}\label{eq:all-derivatives}
 \sup_j\sup_{\Sone\times J}
 \abs{\partial_\psi^m\partial_t^n\rho_j}\le C_{m,n,J}.
\end{equation}
The constants may depend on $A,r,R,I,J,m,n$, but not on initial
curvature, initial curvature derivatives, or a positive curvature
lower bound.
\end{lemma}
\begin{proof}
Choose compact intervals
\[
 J\Subset J_2\Subset J_1\Subset I^\circ=(a,b).
\]
Lemma~\ref{lem:tso} gives a curvature upper bound on
$\Sone\times J_1$ which is uniform in $j$.  Together with
\eqref{eq:radial-C1}, \eqref{eq:radial-k}, \eqref{eq:radial-speed},
and \eqref{eq:iso-basic}, this yields
\begin{equation}\label{eq:rho-C21}
 r\le\rho_j\le R,
 \qquad
 |\rho_{j,\psi}|+|\rho_{j,\psi\psi}|+|\rho_{j,t}|\le C
 \quad\hbox{on }\Sone\times J_1.
\end{equation}
Moreover, \eqref{eq:lambda-evol} gives
\begin{equation}\label{eq:lambda-lipschitz}
 0\le\lambda_j'
 \le\lambda_j\norm{\kappa_j-\lambda_j}_\infty^2\le C,
\end{equation}
so the nonlocal coefficient is uniformly Lipschitz in time.

Write \eqref{eq:radial-pde} as
\begin{equation}\label{eq:radial-quasilinear}
 \rho_{j,t}=a_j\rho_{j,\psi\psi}+B_j,
 \qquad
 a_j=\frac1{\rho_j^2+\rho_{j,\psi}^2},
\end{equation}
where $B_j=B(\rho_j,\rho_{j,\psi},\lambda_j)$ is the lower-order term
in \eqref{eq:radial-pde}.  It remains to justify the time regularity of $\rho_{j,\psi}$ needed
for the Schauder estimate. For $s,t\in J_1$, set
$f(\psi)=\rho_j(\psi,t)-\rho_j(\psi,s)$. By
\eqref{eq:rho-C21},
\[
 \|f\|_\infty\le C|t-s|,
 \qquad
 \|f_{\psi\psi}\|_\infty\le 2C.
\]
The elementary one-dimensional interpolation inequality on $\Sone$
\[
 \|f_\psi\|_\infty^2
 \le C_{\rm int}\|f\|_\infty
 \bigl(\|f_{\psi\psi}\|_\infty+\|f\|_\infty\bigr),
\]
which follows from Taylor's formula and optimization of the difference
quotient, gives
\begin{equation}\label{eq:rho-psi-time-holder}
 \|\rho_{j,\psi}(\cdot,t)-\rho_{j,\psi}(\cdot,s)\|_\infty
 \le C|t-s|^{1/2}.
\end{equation}
The bounds for $\rho_{j,\psi}$ and $\rho_{j,\psi\psi}$ in
\eqref{eq:rho-C21} imply that $\rho_j$ and $\rho_{j,\psi}$ are uniformly
Lipschitz in $\psi$. Likewise, the bounds for $\rho_{j,t}$ and
$\lambda_j'$ imply that $\rho_j$ and $\lambda_j$ are uniformly
Lipschitz in time. Together with
\eqref{eq:rho-psi-time-holder}, this shows that, for every fixed
$0<\gamma<1$, the coefficients $a_j$ and the inhomogeneous terms
$B_j$ are uniformly bounded in the parabolic H\"older space
$C^{\gamma,\gamma/2}(\Sone\times J_1)$. By
\eqref{eq:radial-ellipticity}, the ellipticity constants are uniform in
$j$. Regarding \eqref{eq:radial-quasilinear} as a linear equation with these coefficients already controlled, we apply the interior parabolic Schauder estimate of Lieberman~\cite[Theorem~4.9]{Lieberman1996} to obtain
\[
 \|\rho_j\|_{C^{2+\gamma,1+\gamma/2}(\Sone\times J_2)}\le C.
\]

It remains only to bootstrap on the smaller interval $J$. The functions
$a(\rho,z)$ and $B(\rho,z,\lambda)$ are smooth on the compact range fixed
by \eqref{eq:radial-C1}, and
\[
 \lambda_j(t)=\frac{2\pi}
 {\int_0^{2\pi}\sqrt{\rho_j^2+\rho_{j,\psi}^2}\,\dpsi}
\]
is a smooth nonlocal functional of $(\rho_j,\rho_{j,\psi})$, with its
denominator uniformly bounded away from zero. Differentiating
\eqref{eq:radial-quasilinear} with respect to $\psi$ gives linear
uniformly parabolic equations for the spatial derivatives of $\rho_j$,
whose coefficients have the H\"older regularity already obtained; note
that $\lambda_j$ has no spatial derivatives. Applying the same interior
Schauder estimate successively, each time on a slightly smaller time
interval between $J$ and $J_2$, yields uniform bounds for all spatial
derivatives on $\Sone\times J$. Once these are controlled, the equation
itself and the displayed formula for $\lambda_j$ give bounds for the
time derivatives and mixed derivatives inductively. This proves
\eqref{eq:all-derivatives}, with constants independent of $j$.
\end{proof}

\section{The eternal limit and strict convexity}\label{sec:limit}
\subsection{Smooth compactness and diagonal convergence}
Choose a sequence $\varepsilon_j\downarrow0$, and abbreviate
$T_j=T_{\varepsilon_j}$ and $\Gamma_t^j=\Gamma_t^{\varepsilon_j}$.
For each fixed integer $S\ge1$, discard finitely many indices so that
$T_j>S+3$. Proposition~\ref{prop:balls} then applies on
$[-S-3,S+3]$. Lemma~\ref{lem:radial-regularity} gives all mixed derivative
bounds on $\Sone\times[-S,S]$, uniformly for the remaining indices.

The Arzel\`a--Ascoli theorem, first for finitely many derivatives and then diagonally
in their order, gives a subsequence converging smoothly on
$\Sone\times[-1,1]$. From that subsequence choose one converging smoothly
on $\Sone\times[-2,2]$, and continue. Nestedness ensures that the
limits agree on the overlaps. The diagonal subsequence, still denoted
by $j$, satisfies
\begin{equation}\label{eq:radial-limit}
 \rho_j\longrightarrow\rho_\infty
 \quad\hbox{in }C^\infty_{\mathrm{loc}}(\Sone\times\R).
\end{equation} 
For every fixed $S$,
$r_S\le\rho_\infty\le R_S$ on $\Sone\times[-S,S]$.
Hence
$Y_\infty(\psi,t)=\rho_\infty(\psi,t)\er(\psi)$ is a smooth embedded
closed radial curve at each time. Positivity of $\rho_\infty$ gives
injectivity on $\Sone$, and $|Y_{\infty,\psi}|\ge r_S$ gives regularity.
The enclosed bodies are convex: uniform radial convergence implies
Hausdorff convergence of the convex bodies $K_t^j$ to the body bounded
by $Y_\infty(\cdot,t)$, and convexity is preserved under this limit.
Both fixed reflection symmetries also pass to the limit.

The integral identities
\begin{equation}\label{eq:radial-integrals}
 L_j(t)=\int_0^{2\pi}\sqrt{\rho_j^2+\rho_{j,\psi}^2}\dpsi,
 \qquad
 A_j(t)=\frac12\int_0^{2\pi}\rho_j^2\dpsi=\pi
\end{equation}
show that lengths, areas, and the coefficients $\lambda_j=2\pi/L_j$
pass to the limit on every compact time interval, which means $A_\infty=\pi$
and the limiting radial function satisfies \eqref{eq:radial-pde}
with its own $\lambda_\infty=2\pi/L_\infty$. Thus the evolving curves corresponding to the limit  still satisfy Gage's area-preserving curvature flow \eqref{eq:flow-intro}. See Section~\ref{sec:noncircularity-general-area} for details.
From \eqref{eq:radial-k} and \eqref{eq:radial-limit} we initially obtain
only $\kappa_\infty\ge0$. The next step upgrades this to strict positivity.

\subsection{Strict positivity under the radial parametrization}
\begin{lemma}[Strict convexity of the limit]\label{lem:strict-limit}
The limiting curvature is positive on all of $\Sone\times\R$.
Consequently, for every $S>0$ there is a constant $c_S>0$ such that
\begin{equation}\label{eq:limit-lower-bound}
 \kappa_\infty\ge c_S\quad\hbox{on }\Sone\times[-S,S].
\end{equation}
Along the chosen subsequence, $\kappa_j\ge c_S/2$ on the same cylinder
for all sufficiently large $j$.
\end{lemma}
\begin{proof}
We derive the curvature equation for the radial parametrization of the
limiting flow. Write
$q_\infty=(\rho_\infty^2+\rho_{\infty,\psi}^2)^{1/2}$. From
\eqref{eq:curvature-with-tangential}, \eqref{eq:radial-speed}, and
$\partial_s=q_\infty^{-1}\partial_\psi$, it follows that
\begin{equation}\label{eq:radial-curvature}
 (\kappa_\infty)_t=q_\infty^{-2}(\kappa_\infty)_{\psi\psi}
 +\left(\frac{\eta_\infty}{q_\infty}
 -\frac{(q_\infty)_\psi}{q_\infty^3}\right)(\kappa_\infty)_\psi
 +\kappa_\infty^2(\kappa_\infty-\lambda_\infty),
 \qquad
 \eta_\infty=(\lambda_\infty-\kappa_\infty)
 \frac{\rho_{\infty,\psi}}{\rho_\infty}.
\end{equation}
Here the time derivative fixes $\psi$. On every finite cylinder this
has the form
\begin{equation}\label{eq:linear-k}
\begin{aligned}
 (\kappa_\infty)_t
 &=a_\infty(\kappa_\infty)_{\psi\psi}
 +b_\infty(\kappa_\infty)_\psi+c_\infty\kappa_\infty,\\
 a_\infty&=q_\infty^{-2},\qquad
 b_\infty=\eta_\infty/q_\infty-(q_\infty)_\psi/q_\infty^3,\qquad
 c_\infty=\kappa_\infty(\kappa_\infty-\lambda_\infty),
\end{aligned}
\end{equation}
with smooth bounded coefficients and $a_\infty>0$ bounded away from zero.

Suppose $\kappa_\infty(\psi_0,t_0)=0$. On
$\Sone\times[t_0-1,t_0+1]$, choose $M>\sup c_\infty$ and set
$u=e^{-M(t-(t_0-1))}\kappa_\infty$. Then $u\ge0$ and
\[
 u_t=a_\infty u_{\psi\psi}+b_\infty u_\psi+(c_\infty-M)u,
 \qquad c_\infty-M<0.
\]
Thus $-u$ is nonpositive and attains its maximum $0$ at the interior
point $(\psi_0,t_0)$. By the parabolic strong maximum principle
(see Friedman~\cite[Chapter~2, Section~1]{Friedman1964}),
$u\equiv0$ on $\Sone\times(t_0-1,t_0]$. This contradicts
\[
 \int_{\Gamma_t^\infty}\kappa_\infty\,ds
 =\lim_{j\to\infty}\int_{\Gamma_t^j}\kappa_j\,ds_j
 =2\pi
\]
for every $t$. Hence $\kappa_\infty>0$ everywhere. The positive minimum on the compact cylinder
$\Sone\times[-S,S]$ gives \eqref{eq:limit-lower-bound}, and uniform curvature
convergence on that cylinder then gives the lower bound for the chosen
subsequence.
\end{proof}

\subsection{Noncircularity and general area}\label{sec:noncircularity-general-area}
The normalization $w_j(0)=1$ is preserved under uniform convergence,
so
\begin{equation}\label{eq:noncircle-normalization}
 w_\infty(0)=1,\qquad A_\infty=\pi.
\end{equation}
A circle of area $\pi$ has width $2$, hence $\Gamma_0^\infty$ is not a
circle. In fact \eqref{eq:w-negative} also passes to the limit, so the constructed curves are noncircular for every $t\leq 0$.

Finally, to show the limiting curves actually satisfy the original Gage area-preserving curvature flow \eqref{eq:flow-intro}, define a parametrization of $\Gamma_t^\infty$ by
\[
 \Gamma^\infty(u,t)=Y_\infty(\Phi(u,t),t),\qquad \Phi(u,0)=u,
\]
where the time-dependent diffeomorphism of $\Sone$ solves
\begin{equation}\label{eq:normal-reparametrization}
 \Phi_t(u,t)=-\frac{\eta_\infty}{q_\infty}(\Phi(u,t),t).
\end{equation}
The vector field is smooth and bounded, with bounded spatial derivatives,
on every finite time interval. Its flow exists both forward and backward
on every finite time interval and consists of
orientation-preserving diffeomorphisms. The chain rule gives
\[
 \frac{\partial\Gamma^\infty}{\partial t}
 = (\kappa_\infty-\lambda_\infty)\Nin
 +(\eta_\infty+q_\infty\Phi_t)T
 = (\kappa_\infty-\lambda_\infty)\Nin.
\]
This verifies the original parametrized flow equation on all of $\R$.

By Theorem~\ref{thm:forward}, the constructed solution converges smoothly,
up to parametrization, to the unit circle centered at the origin as
$t\to+\infty$, where the center follows from the two reflection symmetries.
For general $A>0$, let $r_A=\sqrt{A/\pi}$ and set
\begin{equation}\label{eq:fixed-scaling}
 \Gamma_A(u,t)=r_A\Gamma^\infty\bigl(u,t/r_A^2\bigr).
\end{equation}
Curvature and average curvature both scale by $r_A^{-1}$, so
\eqref{eq:fixed-scaling} is again a Gage area-preserving curvature flow, now of area $A$ and
vertical width $r_A$ at $t=0$. This proves parts (i)--(iii) and the
normalization statement in Theorem~\ref{thm:existence}. The backward
width behavior in part (iv) follows from Corollary~\ref{cor:thin} below.

\begin{remark}
The argument proves existence of at least one subsequential limit.
It does not show that different sequences of thin initial curves give
the same eternal solution. The geometric construction and the
strict-convexity argument require only local-in-time uniform estimates.
\end{remark}

\section{Backward degeneration and rigidity}\label{sec:rigidity}
In this section, reflection symmetry is not assumed. For every $t\in\mathbb R$, $\Gamma_t$ is a smooth embedded strictly convex
closed curve of fixed area $A>0$.
Let $\kappa_{max}(t)$ and $\kappa_{min}(t)$ denote the curvature extrema.

\subsection{The isoperimetric deficit}
Gage's isoperimetric curvature inequality~\cite{Gage1983} is
\begin{equation}\label{eq:gage-ineq}
 \int_{\Gamma_t}\kappa^2\ds\ge\frac{\pi L(t)}{A}.
\end{equation}
Combining it with \eqref{eq:length-evol}, for $D=L^2-4\pi A$ we obtain
\begin{equation}\label{eq:D-ode}
 D'=2LL'
 \le-\frac{2\pi}{A}L^2+8\pi^2
 =-\frac{2\pi}{A}D.
\end{equation}
Thus, with $\omega=\pi/A$,
\begin{align}
 D(t)&\le D(s)e^{-2\omega(t-s)}&& (s\le t),\label{eq:D-forward}\\
 D(t)&\ge D(t_*)e^{2\omega(t_*-t)}&& (t\le t_*).\label{eq:D-backward}
\end{align}
\begin{proposition}[Necessary backward degeneration]\label{prop:degeneration}
Assume that $\{\Gamma_t\}_{t\in\mathbb R}$ is a nonstationary
eternal solution of Gage's area-preserving curvature flow \eqref{eq:flow-intro}, and choose $t_*$ with
$D_*=D(t_*)>0$. Then for $t\le t_*$,
\begin{align}
 L(t)^2&\ge4\pi A+D_*e^{2\omega(t_*-t)},\label{eq:L-lower}\\
 \kappa_{max}(t)&\ge\frac{L(t)}{2A},
 &\kappa_{min}(t)&\le\frac{2\pi}{L(t)},\label{eq:k-extrema}\\
 \frac{\kappa_{max}(t)}{\kappa_{min}(t)}
 &\ge\frac{L(t)^2}{4\pi A},
 &\frac{\lambda(t)}{\kappa_{max}(t)}
 &\le\frac{4\pi A}{L(t)^2}.\label{eq:ratio-bounds}
\end{align}
In particular, as $t\to-\infty$,
\[
 L(t),\ \diam(K_t),\ \kappa_{max}(t)\longrightarrow\infty,
 \qquad \lambda(t),\ \kappa_{min}(t)\longrightarrow0.
\]
Moreover,
\begin{equation}\label{eq:speed-lower}
 \norm{\kappa-\lambda}_\infty
 \ge\kappa_{max}-\lambda
 \ge\frac{D(t)}{2AL(t)}.
\end{equation}
\end{proposition}
\begin{proof}
First, a nonstationary solution has such a $t_*$: if $\Gamma_t$ were a circle for every $t$, its normal speed would vanish
identically and its center could not move. Equation~\eqref{eq:L-lower} follows from \eqref{eq:D-backward}.
Direct calculation shows
\[
 \frac{\pi L}{A}\le\int\kappa^2\ds
 \le2\pi\kappa_{max}
\]
and
\[
 L(t)=\int \frac{\kappa}{\kappa}ds\le\frac{2\pi}{\kappa_{min}(t)} 
\]
which give the maximum-curvature and minimum-curvature estimates. The ratio bounds follow at once.
Equation~\eqref{eq:cauchy} supplies $\diam(K_t)\ge L(t)/\pi$.
Finally,
$L/(2A)-2\pi/L=D/(2AL)$ proves \eqref{eq:speed-lower}.
\end{proof}

\begin{proof}[Proof of Theorem~\ref{thm:growth-intro}]
The deficit estimate is \eqref{eq:D-backward}.
Equation~\eqref{eq:L-lower} and then \eqref{eq:k-extrema} give the stated
exponential lower bounds for length and maximum curvature.
For sufficiently negative $t$, $D(t)\ge4\pi A$, so
$L(t)=\sqrt{D(t)+4\pi A}\le\sqrt{2D(t)}$ and
\[
 \norm{\kappa-\lambda}_\infty
 \ge\frac{\sqrt{D(t)}}{2\sqrt2 A}
 \ge\frac{\sqrt{D_*}}{2\sqrt2 A}e^{\omega(t_*-t)}.
\]
Thus any nonstationary eternal solution has a strictly positive lower
limit in \eqref{eq:rigidity-main} for each of the three choices of $Q$.
If \eqref{eq:rigidity-main} holds, the solution is a circle of radius $\sqrt{A/\pi}$ at each time.
\end{proof}

\begin{corollary}[Subcritical backward growth]\label{cor:subcritical}
If for one of $Q=L,\kappa_{max},\norm{\kappa-\lambda}_\infty$,
\[
 Q(t)=O\bigl(e^{\beta(-t)}\bigr)\quad(t\to-\infty)
 \qquad\hbox{with }0\le\beta<\pi/A,
\]
then the eternal solution is a fixed circle. In particular, the same
conclusion holds if one of these quantities is bounded, or grows at
most polynomially, as $t\to-\infty$.
\end{corollary}
\begin{proof}
Each stated bound implies \eqref{eq:rigidity-main}.
\end{proof}

\subsection{Further elementary rigidity criteria}
Define the scale-invariant curvature oscillation by
\begin{equation}\label{eq:Kosc}
 \Kosc(t)=L(t)\int_{\Gamma_t}(\kappa-\lambda)^2\ds.
\end{equation}
This quantity is also used in the analysis of immortal area-preserving
flows; see~\cite{Miura2024}. From \eqref{eq:gage-ineq},
\begin{equation}\label{eq:Kosc-lower}
 \Kosc=L\int\kappa^2\ds-4\pi^2
 \ge\frac\pi A D.
\end{equation}

\begin{corollary}[Bounded backward geometry]\label{cor:bounded}
A compact strictly convex eternal solution of Gage's area-preserving curvature flow \eqref{eq:flow-intro} is a fixed circle if
any one of the following quantities is uniformly bounded on some
backward half-line $(-\infty,t_0]$:
\begin{enumerate}
 \item its extrinsic diameter;
 \item its curvature ratio $\kappa_{max}/\kappa_{min}$;
 \item its curvature oscillation $\Kosc$.
\end{enumerate}
The same conclusion holds if $\kappa_{min}$ has a uniform positive
lower bound on such a half-line.
\end{corollary}
\begin{proof}
A diameter bound controls $L$ by \eqref{eq:cauchy}.
A curvature-ratio bound controls $L$ by \eqref{eq:ratio-bounds}.
A bound for $\Kosc$ controls $D$ by \eqref{eq:Kosc-lower} and hence
controls $L$. All three cases reduce to Corollary~\ref{cor:subcritical}.
Finally, if $\kappa_{min}\ge c>0$, then
$2\pi=\int\kappa\ds\ge cL$, giving the same reduction.
\end{proof}

\begin{corollary}[Line-like backward degeneration of the constructed solution]\label{cor:thin}
For the solution of area $\pi$ constructed in Theorem \ref{thm:existence}, the vertical and horizontal
widths $w(t)$ and $d(t)$ satisfy
\[
 w(t)\longrightarrow0,\qquad d(t)\longrightarrow\infty
 \qquad(t\to-\infty).
\]
More quantitatively, for sufficiently negative $t$,
\begin{equation}\label{eq:width-two-rates}
 e^{2t}\le w(t)\le C e^t,
\end{equation}
where $C>0$ is a time-independent constant.
\end{corollary}
\begin{proof}
The lower bound is \eqref{eq:w-negative} in the limit.
For $t\le0$, $w\le1$, $d\le2\pi/w$, and
$L\le2(d+w)\le4\pi/w+2$. Hence, once $L>2$,
\[
 w\le\frac{4\pi}{L-2}.
\]
Since $D(0)>0$, \eqref{eq:L-lower} gives $L(t)\ge ce^{-t}$ for some $c>0$. The upper bound follows, and $d\ge\pi/w$ proves divergence of the
horizontal width. The general-area statement in
Theorem~\ref{thm:existence}(iv) follows from the scaling
\eqref{eq:fixed-scaling}.
\end{proof}

\section*{Acknowledgements}
The authors would like to thank Professor Yuan Lou for helpful discussions on the problem considered in this paper. This work is partially supported by the NSF of China
12471193, 12271092, 11871148, 11101078, 2023 Qinglan Project of Jiangsu Province and the Jiangsu Provincial Scientific Research Center of Applied Mathematics under Grant No. BK20233002.


\begin{thebibliography}{99}

\bibitem{AiChouWei2001}
J.~Ai, K.S.~Chou and J.~Wei,
Self-similar solutions for the anisotropic affine curve shortening problem,
\emph{Calc. Var. Partial Differential Equations}, \textbf{13} (2001), 311--337.

\bibitem{Andrews1998}
B.~Andrews,
Evolving convex curves,
\emph{Calc. Var. Partial Differential Equations}, \textbf{7} (1998), 315--371.

\bibitem{Andrews2003}
B.~Andrews,
Classification of limiting shapes for isotropic curve flows,
\emph{J. Amer. Math. Soc.}, \textbf{16} (2003), 443--459.

\bibitem{BCNSWW2022}
T.~Bourni, J.~Clutterbuck, X.H.~Nguyen, A.~Stancu, G.~Wei and V.M.~Wheeler,
Ancient solutions for flow by powers of the curvature in $\mathbb R^2$,
\emph{Calc. Var. Partial Differential Equations}, \textbf{61} (2022), Paper No.~44, 14 pp.

\bibitem{BourniLangford2023}
T.~Bourni and M.~Langford,
Classification of convex ancient free-boundary curve-shortening flows in the disc,
\emph{Anal. PDE}, \textbf{16} (2023), 2225--2240.

\bibitem{BLT2020}
T.~Bourni, M.~Langford and G.~Tinaglia,
Convex ancient solutions to curve shortening flow,
\emph{Calc. Var. Partial Differential Equations}, \textbf{59} (2020),
Paper No.~133.

\bibitem{BourniRichards2024}
T.~Bourni and B.~Richards,
Convex ancient solutions to anisotropic curve shortening flow,
\emph{Rev. Mat. Iberoam.}, \textbf{40} (2024), 2311--2324.

\bibitem{Cernomazov2025}
N.~Cernomazov,
Shrinkers of the area-preserving curve-shortening flow: existence and saddle-point property,
arXiv:2508.00352, 2025.

\bibitem{ChenAffine2015}
S.B.~Chen,
Classifying convex compact ancient solutions to the affine curve shortening flow,
\emph{J. Geom. Anal.}, \textbf{25} (2015), 1075--1079.

\bibitem{Chen2015}
S.B.~Chen,
Convex solutions to the power-of-mean curvature flow,
\emph{Pacific J. Math.}, \textbf{276} (2015), 117--141.

\bibitem{ChoiSun2022}
K.~Choi and L.~Sun,
Ancient finite entropy flows by powers of curvature in $\mathbb R^2$,
\emph{Nonlinear Anal.}, \textbf{216} (2022), Paper No.~112673.

\bibitem{ChoiSun2025}
K.~Choi and L.~Sun,
Classification of ancient flows by sub-affine-critical powers of curvature in $\mathbb R^2$,
\emph{J. Funct. Anal.}, \textbf{288} (2025), Paper No.~110865.

\bibitem{ChouZhu2001}
K.S.~Chou and X.P.~Zhu,
\emph{The Curve Shortening Problem},
Chapman \& Hall/CRC, Boca Raton, FL, 2001.

\bibitem{DHS2010}
P.~Daskalopoulos, R.S.~Hamilton and N.~Sesum,
Classification of compact ancient solutions to the curve shortening flow,
\emph{J. Differential Geom.}, \textbf{84} (2010), 455--464.

\bibitem{Dittberner2021}
F.~Dittberner,
Curve flows with a global forcing term,
\emph{J. Geom. Anal.}, \textbf{31} (2021), 8414--8459.


\bibitem{Friedman1964}
A.~Friedman,
\emph{Partial Differential Equations of Parabolic Type},
Prentice-Hall, Inc., Englewood Cliffs, NJ, 1964.

\bibitem{Gage1983}
M.E.~Gage,
An isoperimetric inequality with applications to curve shortening,
\emph{Duke Math. J.}, \textbf{50} (1983), 1225--1229.

\bibitem{Gage1986}
M.E.~Gage,
On an area-preserving evolution equation for plane curves,
\emph{Contemp. Math.}, \textbf{51} (1986), 51--62.

\bibitem{Gage1993}
M.E.~Gage,
Evolving plane curves by curvature in relative geometries,
\emph{Duke Math. J.}, \textbf{72} (1993), 441--466.

\bibitem{GageHamilton1986}
M.E.~Gage and R.S.~Hamilton,
The heat equation shrinking convex plane curves,
\emph{J. Differential Geom.}, \textbf{23} (1986), 69--96.

\bibitem{GageLi1994}
M.E.~Gage and Y.~Li,
Evolving plane curves by curvature in relative geometries II,
\emph{Duke Math. J.}, \textbf{75} (1994), 79--98.

\bibitem{GaoPan2023}
L.Y.~Gao and S.L.~Pan,
Star-shaped centrosymmetric curves under Gage's area-preserving flow,
\emph{J. Geom. Anal.}, \textbf{33} (2023), Paper No.~348, 25 pp.

\bibitem{GaoZhangZhang2024}
L.Y.~Gao, S.C.~Zhang and Y.T.~Zhang,
Star-shaped curves under Gage's area-preserving flow and the CSF,
arXiv:2412.18102, 2024.

\bibitem{Grayson1987}
M.A.~Grayson,
The heat equation shrinks embedded plane curves to round points,
\emph{J. Differential Geom.}, \textbf{26} (1987), 285--314.

\bibitem{Ivaki2016}
M.N.~Ivaki,
Classification of compact convex ancient solutions of the planar affine normal flow,
\emph{J. Geom. Anal.}, \textbf{26} (2016), 663--671.

\bibitem{JiangWangWei2011}
M.~Jiang, L.~Wang and J.~Wei,
$2\pi$-periodic self-similar solutions for the anisotropic affine curve shortening problem,
\emph{Calc. Var. Partial Differential Equations}, \textbf{41} (2011), 535--565.

\bibitem{JiangWei2016}
M.~Jiang and J.~Wei,
$2\pi$-periodic self-similar solutions for the anisotropic affine curve shortening problem II,
\emph{Discrete Contin. Dyn. Syst.}, \textbf{36} (2016), 785--803.

\bibitem{JiangQuYang2026}
X.J.~Jiang, C.Z.~Qu and Y.~Yang,
An eternal hypersurface flow arising in centro-affine geometry,
\emph{J. Funct. Anal.}, \textbf{290} (2026), Paper No.~111347.

\bibitem{JiangYangYu2023}
X.J.~Jiang, Y.~Yang and Y.H.~Yu,
An eternal curve flow in centro-affine geometry,
\emph{J. Funct. Anal.}, \textbf{284} (2023), Paper No.~109904.

\bibitem{LangfordLiuMcNamara2025}
M.~Langford, Y.X.~Liu and G.~McNamara,
Ancient curve shortening flow in the disc with mixed boundary condition,
\emph{Arnold Math. J.}, \textbf{11} (2025), 93--116.

\bibitem{Lieberman1996}
G.M.~Lieberman,
\emph{Second Order Parabolic Differential Equations},
World Scientific Publishing Co., Inc., River Edge, NJ, 1996.

\bibitem{LoftinTsui2008}
J.~Loftin and M.P.~Tsui,
Ancient solutions of the affine normal flow,
\emph{J. Differential Geom.}, \textbf{78} (2008), 113--162.

\bibitem{Mader2015}
E.~M\"ader-Baumdicker,
The area preserving curve shortening flow with Neumann free boundary conditions,
\emph{Geom. Flows}, \textbf{1} (2015), 34--79.

\bibitem{Miura2024}
T.~Miura,
Asymptotic circularity of immortal area-preserving curvature flows,
arXiv:2410.06183, 2024.

\bibitem{Tso1985}
K.S.~Tso,
Deforming a hypersurface by its Gauss--Kronecker curvature,
\emph{Comm. Pure Appl. Math.}, \textbf{38} (1985), 867--882.

\bibitem{TsaiWang2015}
D.H.~Tsai and X.L.~Wang,
On length-preserving and area-preserving nonlocal flow of convex closed plane curves,
\emph{Calc. Var. Partial Differential Equations}, \textbf{54} (2015), 3603--3622.

\bibitem{Wang2011}
X.J.~Wang,
Convex solutions to the mean curvature flow,
\emph{Ann. of Math. (2)}, \textbf{173} (2011), 1185--1239.

\bibitem{ZhangOlsonKhanAngenent2023}
Y.Z.~Zhang, C.~Olson, I.~Khan and S.~Angenent,
Nonconvex ancient solutions to curve shortening flow,
\emph{Trans. Amer. Math. Soc.}, \textbf{376} (2023), 8383--8409.

\end{thebibliography}
\end{document}